\documentclass{scrartcl}
\usepackage{preamble}

\begin{document}
\maketitle
\begin{abstract}
    We construct a euclidean topology on the group of birational transformations of a geometrically integral projective variety over a local field, which makes it into a 
    Hausdorff topological group. This generalizes a construction of Blanc and Furter~\cite{Blanc_2013}, and builds on previous 
    work by Regeta, Urech and van Santen~\cite{regeta2024structurealgebraicfamiliesbirational}. We characterize this topology as the finest topology for which all morphisms induced by algebraic families of birational transformations are continuous. Moreover, we show that the resulting space is sequential and that every compact subset consists of birational transformations of bounded degree.
\end{abstract}
\vspace{1cm}
\tableofcontents
\section{Introduction}
Let $k$ be a field, and let $X$ be a geometrically integral variety over $k$. In this paper, a variety over $k$ is a reduced, separated $k$-scheme of finite type. We are interested in the group $\Bir(X)$ of birational transformations of $X$.
Ever since the foundational papers of Cremona, the study of $\Bir(X)$ has been an active area of research. The most familiar special case is $X = \P^n$, where the group of birational transformations is then often called the \emph{Cremona group}. 

To understand a group, one often endows it with additional structure. For instance, 
one may try to make it into a topological group or an algebraic group. For groups of birational transformations, these structures should be compatible with algebraic families in the following sense.
\begin{definition}\label{def:1.1}
    Let $A$ be a variety over $k$. An \emph{algebraic family of birational transformations of $X$ parametrized by $A$} is an $A$-birational map 
    \begin{equation*}
        \theta \colon A \times X \overset{\sim}{\dashrightarrow} A \times X,
    \end{equation*}
    inducing an isomorphism between dense open subsets of $A \times X$ that project surjectively onto $A$. Being $A$-birational means that this birational map commutes with the projections to $A$. Such an algebraic family induces a map 
    \begin{align*}
        \rho_\theta \colon A(k) \to \Bir(X) 
    \end{align*}
    in the following way: if $\theta$ induces an isomorphism between $U$ and $V$, and $a$ is a $k$-point of $A$, then the fibers of $U$ and $V$ over $a$ are naturally identified with open subsets of $X$. Since $U$ and $V$ project surjectively onto $A$, these fibers are non-empty, and hence the induced isomorphism between these fibers is an element of $\Bir(X)$.
    The map $\rho_\theta$ is called a \emph{morphism}. The \emph{Zariski topology} on $\Bir(X)$ is the finest topology such that all morphisms are continuous when $A(k)$ is endowed with the Zariski topology.
\end{definition}
The Zariski topology on $\Bir(X)$ was introduced by  Demazure \cite{dem70} and Serre \cite{ser10}. One might ask whether there is an algebraic group structure on $\Bir(X)$ such that morphisms in the sense of Definition~\ref{def:1.1} are morphisms of varieties. This is not the case in general, since the Cremona group of dimension $n \geq 2$ does not admit such a structure. In fact, the Cremona group does not even admit a compatible structure of an ind-algebraic group, which is an infinite dimensional generalization of an algebraic group structure (cf.~\cite[Proposition 3.4]{Blanc_2013}). Although the Cremona group is a large and sometimes mysterious object, it has 
many subgroups that are much better understood. Recall that an algebraic group over $k$ is a smooth $k$-group variety. 

\begin{definition}
    A subgroup $G \leq \Bir(X)$ is called \emph{algebraic} if there exists an algebraic group $H$ over $k$ and a morphism $\rho \colon H \to \Bir(X)$ such that $G = \rho[H]$.
\end{definition}

The Zariski topology on the Cremona group is natural in the sense that it induces the Zariski topology on any algebraic subgroup 
of the Cremona group (see \cite[Proposition 2.17]{Blanc_2013}).

However, the Cremona group is not a topological group with the Zariski topology (if $k$ is infinite). In seeking a topology on the Cremona group making it into a topological group, Serre asked the following question.
\begin{question}
    Is it possible to introduce such a topology on $\mathrm{Cr}_2(\C) \coloneqq \Bir(\P^2_\C)$ that is compatible with the euclidean topologies on $\mathrm{PGL}_3(\C)$ and $\mathrm{PGL}_2(\C) \times \mathrm{PGL}_2(\C)$?
\end{question}
This question was addressed by Blanc and Furter for $\P^n$ in general, and they constructed such a topology in~\cite[Section 5]{Blanc_2013}, aptly naming it the \emph{euclidean topology}. The main theorem of this paper generalizes their construction. Recall that a local field is a locally compact, non-discrete normed field. Over a local field, the set of $k$-points of any variety has a natural euclidean topology (see Proposition~\ref{thm:4.1}).
\begin{introtheorem}[\ref{cor:4.7}, \ref{prop:4.8}, \ref{thm:4.10}]\label{thm:A}
    Let $X$ be a geometrically integral projective variety over a local field $k$. Then there exists a euclidean topology on $\Bir(X)$ which makes it into a Hausdorff topological group. This topology is the finest topology such that all morphisms in the sense of Definition~\ref{def:1.1} are continuous when $A(k)$ is endowed with the euclidean topology.
\end{introtheorem}
After constructing this topology, we study some of its elementary topological properties. We show, e.g., that the resulting topological space is sequential and prove a boundedness property of its compact subsets. 

The proof of Theorem~\ref{thm:A} relies on an understanding of the structure of $\Bir(X)$ that was found by Regeta, Urech and van Santen~\cite[Section 4]{regeta2024structurealgebraicfamiliesbirational}. They formulate and prove their results over algebraically closed fields. We generalize some of them to arbitrary fields, most notably the following result.
\begin{introtheorem}[\ref{thm:locclosed}, \ref{prop:2.7}, \ref{prop:2.9}]\label{thm:B}
    Let $X$ be a geometrically integral projective variety over a field $k$. There exists a sequence $(\mathrm{H}_d, \pi_d)_{d \in \N_0}$ of quasiprojective $k$-varieties $\mathrm{H}_d$ and morphisms $\pi_d \colon \mathrm{H}_d(k) \to \Bir(X)$, such that $(\pi_d[\mathrm{H}_d(k)])_{d \in \N_0}$ is an ascending filtration of $\Bir(X)$. Moreover, every morphism $\rho \colon A(k) \to \Bir(X)$ locally factors through one of the $\pi_d$ via a morphism of varieties.
\end{introtheorem}
Let us explain how Theorem~\ref{thm:B} can be used to construct the euclidean topology on $\Bir(X)$. As mentioned above, if $k$ is a local field, then $\mathrm{H}_d(k)$ carries a euclidean topology, inducing on $\pi_d[\mathrm{H}_d(k)]$ the corresponding quotient topology. We then obtain a topology on $\Bir(X)$, in which a set $U$ is open if and only if $U \cap \pi_d[\mathrm{H}_d(k)]$ is open for all $d \geq 0$.

\begin{ack} 
     First and foremost, I would like to thank Christian Urech. I am deeply indebted to him for suggesting the topic of the present paper as a Master's thesis, for giving me detailed feedback on it and for his guidance in many things mathematical and non-mathematical. I would also like to thank David Loeffler for helpful feedback on the presentation of this paper. Finally, Gabriel Ribeiro has shared much advice on what constitutes a good paper, for which I am grateful.

     An AI model was used to assist with checking the manuscript for errors and improving the exposition, particularly the presentation of algebraic families in Section~\ref{section:5}. I take full responsibility for the mathematical content, the correctness of the results, and proper attribution.
\end{ack}
\section{The Group of Birational Transformations}\label{section:5}

In this section, we study the group of birational transformations of a geometrically integral projective variety in more detail. The main result consists of the construction of a sequence of quasiprojective varieties, together with maps from their $k$-points to $\Bir(X)$, such that the union of the images of these maps exhausts $\Bir(X)$. We then study some straightforward functoriality properties of our construction and its relation with algebraic families of birational transformations.

Throughout this section, we fix a field $k$, a geometrically integral projective $k$-variety $X$ and a non-degenerate closed embedding $X \incl \P^n_k$. The corresponding homogeneous coordinate ring is denoted by $\mathrm{S}(X) = k[T_0, \ldots, T_n]/\mathrm{I}(X)$.
This section generalizes parts of~\cite[Section 4]{regeta2024structurealgebraicfamiliesbirational} to arbitrary fields and follows the arguments therein closely.

\begin{definition}
    For $d \geq 0$, define 
    \begin{equation*}
        \mathrm{P}_d \coloneqq \P\left((\mathrm{S}(X)_d)^{n + 1}\right),
    \end{equation*}
    so that $\mathrm{P}_d(k) = ((\mathrm{S}(X)_d)^{n + 1} \setminus \{0\})/k^\times$.
\end{definition}

\begin{lemma}\label{lemma:6.1}
    For each $d \in \N_0$, there exists a closed subscheme $\mathrm{W}_d \incl \mathrm{P}_d$ such that 
    \begin{equation*}
        \mathrm{W}_d(k) = \{[f_0 : \ldots : f_n] \in \mathrm{P}_d(k) \mid \forall r \in \mathrm{I}(X) \text{ homogeneous} \colon r(f_0, \ldots, f_n) = 0\}.
    \end{equation*}
\end{lemma}

\begin{proof}
    Pick a basis $(\bar{Q_1}, \ldots, \bar{Q_N})$ of $k[T_0, \ldots, T_n]_d/\mathrm{I}(X)_d \cong \mathrm{S}(X)_d$, where the overline means reduction modulo $\mathrm{I}(X)_d$.
    This choice of basis induces a basis of $(\mathrm{S}(X)_d)^{n + 1}$ and hence an isomorphism 
    \begin{equation*}
        \mathrm{P}_d \cong \mathrm{Proj}(k[S_{01}, \ldots, S_{0N}, \ldots, S_{n1}, \ldots, S_{nN}]) \eqqcolon \mathrm{Proj}(k[\mathbf{S}]).
    \end{equation*}
    It is illuminating to see the action of this isomorphism on $k$-points: a $k$-point of $\mathrm{P}_d$ has homogeneous coordinates 
    $[f_0 : \ldots : f_n]$, where the $f_i$ are elements of $\mathrm{S}(X)_d$ not all zero. Each of the $f_i$ can be written uniquely as 
    \begin{equation*}
        f_i = \sum_{j = 1}^N a_{ij}\bar{Q_j}
    \end{equation*}
    with $a_{ij} \in k$, and scaling all the $f_i$ by an element of $k^\times$ scales all the $a_{ij}$ simultaneously by the same parameter. Hence we obtain a 
    $k$-point $[a_{01} : \ldots : a_{nN}]$ of $\mathrm{Proj}(k[\mathbf{S}])$. 
    
    We will now use the coordinates we introduced on $\mathrm{P}_d$ to construct 
    explicit sections that cut out a closed subscheme $\mathrm{W}_d$ with the desired property. Let $r_1, \ldots, r_s \in \mathrm{I}(X)$ be homogeneous generators and let 
    $q_l \coloneqq \deg(r_l)$. Consider the $k[\mathbf{S}]$-algebra 
    \begin{equation*}
        k[\mathbf{S}] \otimes_k \mathrm{S}(X) = \bigoplus_{m \in \N_0} k[\mathbf{S}] \otimes_k \mathrm{S}(X)_m.
    \end{equation*}
    It contains the elements 
    \begin{equation*}
        F_i \coloneqq \sum_{j = 1}^N S_{ij}\bar{Q_j} \in k[\mathbf{S}] \otimes_k \mathrm{S}(X)_d
    \end{equation*}
    for $i = 0, \ldots, n$. By homogeneity of the $r_l$ we then get elements 
    \begin{equation*}
        r_l(F_0, \ldots, F_n) \in k[\mathbf{S}] \otimes_k \mathrm{S}(X)_{dq_l}.
    \end{equation*}
    For each $l = 1, \ldots, s$, pick a $k$-basis of $\mathrm{S}(X)_{dq_l}$, which also gives a $k[\mathbf{S}]$-basis of $k[\mathbf{S}] \otimes_k \mathrm{S}(X)_{dq_l}$. Expanding 
    $r_l(F_0, \ldots, F_n)$ in this basis, we obtain coefficients $\alpha_{l1}, \ldots, \alpha_{lN_l} \in k[\mathbf{S}]$, homogeneous of degree $q_l$. We define 
    $\mathrm{W}_d$ to be the vanishing locus of these coefficients for all $l$. Observe that this construction is independent of the choice of homogeneous generators. To see this, 
    it suffices to consider the case where a homogeneous element $r \in \mathrm{I}(X)$ is added to the given set of generators. We may then write 
    \begin{equation*}
        r = \sum_{l = 1}^{s} h_lr_l
    \end{equation*}
    for $h_l \in k[T_0, \ldots, T_n]$ homogeneous. Thus, 
    \begin{equation*}
        r(F_0, \ldots, F_n) = \sum_{l = 1}^s h_l(F_0, \ldots, F_n)r_l(F_0, \ldots, F_n),
    \end{equation*}
    and therefore the vanishing of the coefficients of $r(F_0, \ldots, F_n)$ is already implied by the vanishing of the $\alpha_{lj}$.
    
    We conclude by showing that $\mathrm{W}_d$ has the desired $k$-points. A $k$-point of $\mathrm{W}_d$ is a
    $k$-point of $\mathrm{P}_d$ at which all $\alpha_{lj}$ vanish. Pick such a $k$-point. Via the isomorphism described above, it translates to a tuple of elements of $\mathrm{S}(X)_d$, and 
    by construction of the $F_i$, all the $r_l$ vanish at this tuple. Now let $r \in \mathrm{I}(X)$ be an arbitrary homogeneous element. Then $r_1, \ldots, r_s, r$ also generate $\mathrm{I}(X)$.
    Given that the construction of $\mathrm{W}_d$ was independent of the choice of generators, it follows that $r$ must also vanish at the tuple. Conversely, given a $k$-point of $\mathrm{P}_d$ 
    at which some $\alpha_{lj}$ does not vanish, some $r_l$ does not vanish at the corresponding tuple. This completes the proof.
\end{proof}

Since the embedding of $X$ into $\P^n_k$ is non-degenerate, $\bar{T_0} \neq 0$. Furthermore, $\mathrm{S}(X)$ is an integral domain since $X$ is integral, whence multiplication by $\bar{T_0}$ in each component defines an injection 
\begin{equation*}
    (\mathrm{S}(X)_d)^{n + 1} \incl (\mathrm{S}(X)_{d + 1})^{n + 1}.
\end{equation*}
This induces in turn a closed embedding $\mathrm{P}_d \incl \mathrm{P}_{d + 1}$. Since 
\begin{equation*}
    r(\bar{T_0}f_0, \ldots, \bar{T_0}f_n) = \bar{T_0}^qr(f_0, \ldots, f_n)
\end{equation*}
for any homogeneous polynomial $r \in \mathrm{I}(X)$ of degree $q$, this embedding restricts to a closed embedding $\mathrm{W}_d \incl \mathrm{W}_{d + 1}$.

\begin{definition}
    Let $d \in \N_0$. 
    Given $f = [f_0 : \ldots : f_n] \in \mathrm{W}_d(k)$, we denote by $\varphi_f$ the rational map $X \dashrightarrow X$ induced by the $f_i$. Writing $\Rat(X)$ for the set of rational maps $X \dashrightarrow X$, we define the map 
    \begin{align*}
        \pi_d \colon \mathrm{W}_d(k) &\to \Rat(X) \\
        f &\mapsto \varphi_f
    \end{align*}
    and denote its image by $\Rat_{\leq d}(X)$. Finally, define $\Bir_{\leq d}(X) \coloneqq \Rat_{\leq d}(X) \cap \Bir(X)$.
\end{definition}

Note that for every rational map $\varphi \in \Rat(X)$, there exist $d \in \N_0$ and an element $f \in \mathrm{W}_d(k)$ with $\varphi = \varphi_f$.
In other words, 
\begin{equation*}
    \Rat(X) = \bigcup_{d \in \N_0}\Rat_{\leq d}(X) \quad \text{and} \quad \Bir(X) = \bigcup_{d \in \N_0} \Bir_{\leq d}(X).
\end{equation*}
Also, since $\mathrm{W}_d$ is a closed subscheme of $\mathrm{W}_{d + 1}$ in the way described above, these unions are ascending.

It is useful to note that these constructions are compatible with base change to field extensions.
\begin{lemma}\label{lemma:3.4}
    Let $K$ be a field extension of $k$, and denote by $\mathrm{P}_d^K$ and $\mathrm{W}_d^K$ the schemes obtained from applying the above construction to $X_K \incl \P^n_K$. Then 
    \begin{equation*}
        \mathrm{P}_d^K \cong (\mathrm{P}_d)_K \quad \text{and} \quad \mathrm{W}_d^K \cong (\mathrm{W}_d)_K.
    \end{equation*}
\end{lemma}

\begin{proof}
    For $\mathrm{P}_d$, this follows from the standard facts that formation of the homogeneous coordinate ring and projectivization both commute with base change. More precisely, there is an isomorphism of graded rings
    \begin{equation*}
        \mathrm{S}(X_K) \cong \mathrm{S}(X) \otimes_k K,
    \end{equation*}
    where the right-hand side carries the obvious grading. Furthermore, there is a natural isomorphism 
    \begin{equation*}
        \P(V \otimes_k K) \cong \P(V) \times_k \Spec(K)
    \end{equation*}
    for any $k$-vector space $V$. Both taken together immediately give the first isomorphism. The second isomorphism then follows, since the equations cutting out $\mathrm{W}_d^K$ in $\mathrm{P}_d^K$ already have coefficients in $k$. 
\end{proof}

\begin{example}
    The schemes $\mathrm{W}_d$ need not be irreducible or reduced. Assume that $k$ is algebraically closed. Consider $X \coloneqq \mathrm{Proj}(k[T_0, T_1, T_2]/(T_0T_2 - T_1^2))$. Note that $\mathrm{S}(X)$ is isomorphic to the second Veronese subring $k[S_0^2, S_0S_1, S_1^2]$ of $k[S_0, S_1]$.
    Therefore, $X$ is isomorphic to $\P^1$, so it is a geometrically integral projective variety over $k$. We will show that $\mathrm{W}_1$ is neither irreducible nor reduced. We have that
    \begin{equation*}
        \mathrm{P}_1 \cong \P((k[S_0, S_1]_2)^3) \cong \P^8 \eqqcolon \mathrm{Proj}(k[R_{00}, \ldots, R_{22}]).
    \end{equation*}
    Under this identification, $\mathrm{W}_1$ is cut out by the equations 
    \begin{align}
        R_{00}R_{20} - R_{10}^2 &= 0,\label{eq:ex.1} \\
        R_{00}R_{21} + R_{01}R_{20} - 2R_{10}R_{11} &= 0,\label{eq:ex.2} \\
        R_{00}R_{22} + R_{01}R_{21} + R_{02}R_{20} - 2R_{10}R_{12} - R_{11}^2 &= 0,\label{eq:ex.3} \\
        R_{01}R_{22} + R_{02}R_{21} - 2R_{11}R_{12} &= 0, \label{eq:ex.4}\\
        R_{02}R_{22} - R_{12}^2 &= 0.\label{eq:ex.5}
    \end{align}
    To show that $\mathrm{W}_1$ is reducible, it suffices to show that $\mathrm{W}_1(k)$ is reducible. Consider the maps 
    \begin{align*}
        \P^3(k) &\to \mathrm{W}_1(k) \\ 
        [x_{00} : x_{01} : x_{10} : x_{11}] &\mapsto [x_{00}^2 : 2x_{00}x_{01} : x_{01}^2 : x_{00}x_{10} : x_{00}x_{11} + x_{01}x_{10} : x_{01}x_{11} : x_{10}^2 : 2x_{10}x_{11} : x_{11}^2]
    \end{align*}
    and 
    \begin{align*}
        \P^2(k) \times \P^1(k) &\to \mathrm{W}_1(k) \\ 
        ([x_0 : x_1 : x_2], [a : b]) &\mapsto [a^2x_0 : a^2x_1 : a^2x_2 : abx_0 : abx_1 : abx_2 : b^2x_0 : b^2x_1 : b^2x_2],
    \end{align*}
    whose images, denoted by $C_1$ and $C_2$, define closed subsets of $\mathrm{W}_1(k)$. Of course, $\mathrm{W}_1(k)$ is naturally identified with the set of projective triples $[f_0 : f_1 : f_2]$ of homogeneous polynomials of degree $2$ satisfying $f_0f_2 - f_1^2 = 0$. In our description above, the variables correspond to the coefficients of these polynomials in the basis $(S_0^2, S_0S_1, S_1^2)$. The first map takes two homogeneous polynomials $f, g$ of degree $1$ and maps them to $[f^2 : fg : g^2]$, while the second map takes a homogeneous polynomial $f$ of degree $2$ and a point $[a : b]$ and maps them to $[a^2f : abf: b^2f]$.  
    
    This description, together with the fact that $k[S_0, S_1]$ is a unique factorization domain, shows that $C_1$ and $C_2$ cover $\mathrm{W}_1(k)$.
    Neither $C_1$ nor $C_2$ contains the other, since
    \begin{align*}
        [1 : 0 : 0 : 0 : 1 : 0 : 0 : 0 : 1] &\in C_1 \setminus C_2, \\
        p \coloneqq [0 : 1 : 0 : 0 : 0 : 0 : 0 : 0 : 0] &\in C_2 \setminus C_1.
    \end{align*}
     We conclude that $\mathrm{W}_1$ is reducible.

     Finally, we show that $\mathrm{W}_1$ is not reduced at $p$. We pass to the affine chart $\mathrm{D}_+(R_{01})$, on which $p$ corresponds to the origin. We will show that $R_{10} - R_{00}R_{11}$, considered as an element in the local ring at $p$, is a non-zero nilpotent. First, to see that the element is non-zero, consider the ring homomorphism 
     \begin{equation*}
         k[R_{00}, \widehat{R_{01}}, \ldots, R_{22}] \to k[\varepsilon]/(\varepsilon^2)
     \end{equation*}
     given by mapping the variable $R_{10}$ to $\varepsilon$ and all other variables to $0$. This descends to the quotient by the defining equations due to the fact that $\varepsilon^2 = 0$ and further to the localization at the prime ideal corresponding to the point $p$. The image of $R_{10} - R_{00}R_{11}$ is $\varepsilon$, which is non-zero. To see that $R_{10} - R_{00}R_{11}$ is nilpotent, we will show that its fourth power vanishes. Note first that 
     \begin{equation}\label{eq:ex.6}
         (R_{10} - R_{00}R_{11})^2 = -R_{00}^2(R_{21} - R_{11}^2).
     \end{equation}
     Indeed, this follows directly from~\eqref{eq:ex.1} and~\eqref{eq:ex.2}. Analogously, we deduce from~\eqref{eq:ex.4} and~\eqref{eq:ex.5} that 
     \begin{equation*}
         (R_{12} - R_{02}R_{11})^2 = -R_{02}^2(R_{21} - R_{11}^2).
     \end{equation*}
     Finally, we get 
     \begin{equation*}
         (1 - 2R_{00}R_{02})(R_{21} - R_{11}^2) = 2(R_{10} - R_{00}R_{11})(R_{12} - R_{02}R_{11})
     \end{equation*}
     from~\eqref{eq:ex.3}, combined with~\eqref{eq:ex.2} and~\eqref{eq:ex.4}. 
     In particular, 
     \begin{align*}
         (1 - 2R_{00}R_{02})^2(R_{21} - R_{11}^2)^2 &= 4(R_{10} - R_{00}R_{11})^2(R_{12} - R_{02}R_{11})^2 = 4R_{00}^2R_{02}^2(R_{21} - R_{11}^2)^2.
     \end{align*}
     Subtracting the right-hand side, we see that 
     \begin{equation*}
         (1 - 4R_{00}R_{02})(R_{21} - R_{11}^2)^2 = 0.
     \end{equation*}
     Since $1 - 4R_{00}R_{02}$ has non-zero constant term, it is a unit in the local ring at $p$. This shows that $(R_{21} - R_{11}^2)^2 = 0$ and hence finally $(R_{10} - R_{00}R_{11})^4 = 0$ by~\eqref{eq:ex.6}. 
\end{example}

\begin{theorem}\label{thm:simishard}
    For every $d \in \N_0$, there exists $D \in \N$ such that the following holds: For every field extension $K/k$ and for every $\psi \in \Bir_{\leq d}(X_K)$, there is some $g \in \mathrm{W}_D(K)$ with $\varphi_g = \psi^{-1}$.
\end{theorem}

\begin{proof}
    Fix an algebraic closure $\bar{k}$ of $k$. The existence of the integer $D$ for the variety $X_{\bar{k}}$ over $\bar{k}$ is the content of~\cite[Proposition 2.2]{HS17}. In fact, the bound $D$ given there does not depend on $\bar{k}$, meaning that the same $D$ works for any algebraically closed field extension of $\bar{k}$. Now let $K/k$ be an arbitrary field extension and let $\bar{K}$ be an algebraic closure of $K$ containing $\bar{k}$.
    Let $\psi \in \Bir_{\leq d}(X_K)$. Then there exist an integer $M$ and a tuple $h \in \mathrm{W}_{M}(K)$ representing $\psi^{-1}$. Consider the $K$-vector space 
    \begin{equation*}
        V_h \coloneqq \{(g_0, \ldots, g_n) \in (\mathrm{S}(X_K)_D)^{n + 1} \mid \forall 0 \leq i, j \leq n \colon g_ih_j - g_jh_i = 0\}
    \end{equation*}
    and its projectivization $\P(V_h)$. The $\bar{K}$-points of $\P(V_h)$ correspond, by Lemma~\ref{lemma:3.4}, to elements of $\mathrm{W}_D(\bar{K})$ inducing the rational map $(\psi^{-1})_{\bar{K}} = \psi_{\bar{K}}^{-1}$. By choice of $D$, it follows that there exists such a $\bar{K}$-point. In particular, $\P(V_h) \neq \emptyset$, which means that $V_h \neq \{0\}$, and so
    \begin{equation*}
        \P(V_h)(K) = (V_h \setminus \{0\})/K^\times \neq \emptyset.
    \end{equation*}
    Any such $K$-point $g$ lies in $\mathrm{W}_D(K)$ and satisfies $\varphi_g = \psi^{-1}$.
\end{proof}

\begin{theorem}\label{thm:locclosed}
    For $d \in \N_0$, there exists a locally closed subvariety $\mathrm{H}_d \incl \mathrm{W}_d$ such that 
    \begin{equation*}
        \mathrm{H}_d(k) = \{f \in \mathrm{W}_d(k) \mid \varphi_f \in \Bir_{\leq d}(X)\}.
    \end{equation*}
\end{theorem}

\begin{proof}
    We retain the notation from the proof of Lemma~\ref{lemma:6.1}. Pick $D \in \N$ according to Theorem~\ref{thm:simishard}. 
    The general strategy of the proof is as follows: We will construct an open subscheme $\mathrm{U}_d \incl \mathrm{W}_d$ and 
    a closed subscheme $\mathrm{Y}_d \incl \mathrm{W}_d$ such that 
    \begin{align*}
        \mathrm{U}_d(k) &= \{f \in \mathrm{W}_d(k) \mid \exists x \in \dom(\varphi_f) \colon \varphi_f \text{ is étale at } x\}, \\
        \mathrm{Y}_d(k) &= \{f \in \mathrm{W}_d(k) \mid \exists g \in \mathrm{P}_D(k) \forall 0 \leq i, j \leq n \colon g_i(f_0, \ldots, f_n)\bar{T_j} - g_j(f_0, \ldots, f_n)\bar{T_i} = 0\}.
    \end{align*}
    Then we will define $\mathrm{H}_d$ as the scheme-theoretic intersection of $\mathrm{U}_d$ and $\mathrm{Y}_d$ and show that it has the desired $k$-points.
    
    \textbf{Step 1:} Construction of $\mathrm{U}_d$.
    We begin by constructing an open subscheme $\mathrm{A}_d \incl \mathrm{W}_d \times_k X$ such that 
    \begin{equation*}
        \mathrm{A}_d(k) = \{(f, x) \in \mathrm{W}_d(k) \times X(k) \mid \exists i \in \{0, \ldots, n\} \colon f_i(x) \neq 0\}.
    \end{equation*}
   For $i = 0, \ldots, n$, define 
   \begin{equation*}
    G_i \coloneqq \sum_{j = 1}^N S_{ij}Q_j \in k[\mathbf{S}] \otimes_k k[T_0, \ldots, T_n] \cong k[\mathbf{S}, T_0, \ldots, T_n].
   \end{equation*}
   They are bihomogeneous of degree $1$ in the variables of $\mathbf{S}$ and degree $d$ in the variables $T_0, \ldots, T_n$. Thus they are global sections of 
   $\mathcal{O}_{\mathrm{P}_d \times_k X}(1, d)$.
   Their vanishing locus intersected with $\mathrm{W}_d \times_k X$ is a closed 
   subscheme of $\mathrm{W}_d \times_k X$. We define $\mathrm{A}_d$ to be its complement. The $k$-points of $\mathrm{A}_d$ can then be computed the same way as the $k$-points of 
   $\mathrm{W}_d$ in Lemma~\ref{lemma:6.1}. Observe that both $\mathrm{A}_d$ and $\mathrm{W}_d \times_k X$ are $\mathrm{W}_d$-schemes in a natural way and, by construction, 
   the fiber of $\mathrm{A}_d$ over a $k$-point $f \in \mathrm{W}_d(k)$ is precisely $X \setminus \mathrm{V}(f_0, \ldots, f_n)$. We proceed by defining a morphism 
   \begin{equation*}
    \theta_d \colon \mathrm{A}_d \to \mathrm{W}_d \times_k X
   \end{equation*}
   of $\mathrm{W}_d$-schemes with the following property: For any $f \in \mathrm{W}_d(k)$, the diagram 
   \begin{equation}\label{eq:6.1}
    \begin{tikzcd}
        (\mathrm{A}_d)_f \arrow{d}{\sim} \arrow{r}{(\theta_d)_f} & (\mathrm{W}_d \times_k X)_f \arrow{d}{\sim} \\
        X \setminus \mathrm{V}(f_0, \ldots, f_n) \arrow{r}{\varphi_f} & X
    \end{tikzcd}
   \end{equation}
   commutes, where the right downward arrow is the identification 
   \begin{equation*}
    (\mathrm{W}_d \times_k X)_f = \Spec(\kappa(f)) \times_{\mathrm{W}_d} \mathrm{W}_d \times_k X \cong \Spec(k) \times_{\mathrm{W}_d} \mathrm{W}_d \times_k X \cong X.
   \end{equation*}   
   By the universal property of the fiber product, it suffices to provide morphisms $\mathrm{A}_d \to \mathrm{W}_d$ and $\mathrm{A}_d \to X$ separately. The first morphism is simply the projection. 
   We will construct the second morphism on the open cover consisting of the sets where $G_i \neq 0$ for a given $i$. For simplicity, denote this open subset by $\mathrm{A}_{d, i}$. 
   On $\mathrm{A}_{d, i}$, our morphism will be the morphism into $X \cap \mathrm{D}_+(T_i) \cong \Spec((\mathrm{S}(X)_{\bar{T_i}})_0)$ induced by the map of rings 
   \begin{align*}
    (\mathrm{S}(X)_{\bar{T_i}})_0 \to \Gamma(\mathrm{A}_{d, i}, \mathcal{O}_{\mathrm{A}_{d, i}})
   \end{align*}
   defined as follows: The elements of the source are of the form $\frac{\bar{Q}}{\bar{T_i}^m}$, where $\bar{Q} \in \mathrm{S}(X)_m$, and we map this element to 
   $\frac{Q(G_0, \ldots, G_n)}{G_i^m}$. It follows from the definition of $\mathrm{W}_d$ that this is independent of the choice of representative of 
   $\bar{Q}$ and it is straightforward to see that this is in fact a well-defined ring homomorphism. 
   These constructions agree on overlaps and hence glue to a morphism $\mathrm{A}_d \to X$. This finishes the construction of $\theta_d$. Let us now verify that it 
   satisfies~\eqref{eq:6.1}. Indeed, by base-changing to the fiber over $f$, the $G_i$ specialize to the $f_i$, and hence the commutativity of the square on the fiber of each 
   $\mathrm{A}_{d, i}$ follows by construction.

   We turn to the definition of $\mathrm{U}_d$.
   Observe that $X$ is flat over $k$, since any $k$-module is free and thus flat. Furthermore, it is locally of finite presentation. 
   Both of these properties are preserved by base change, which shows that the projection $\mathrm{W}_d \times_k X \to \mathrm{W}_d$ is flat and locally of finite 
   presentation, whence it is open due to~\cite[Tag \href{https://stacks.math.columbia.edu/tag/01UA}{01UA}]{stacks-project}. The étale locus $\mathrm{E}_d$ of the morphism $\theta_d$ is open, and therefore its image in $\mathrm{W}_d$ under the 
   projection is open. We define $\mathrm{U}_d$ to be this open subscheme. We claim that 
   \begin{equation*}
    \mathrm{U}_d(k) = \{f \in \mathrm{W}_d(k) \mid \exists x \in \dom(\varphi_f) \colon \varphi_f \text{ is étale at } x\}.
   \end{equation*}
   To see this, we will apply~\cite[Corollary 18.77]{wedhorn2} to the morphism $\theta_d$ of $\mathrm{W}_d$-schemes. The base $\mathrm{W}_d$ is locally noetherian, the scheme $\mathrm{W}_d \times_k X$ is 
   locally of finite type and flat over $\mathrm{W}_d$ as explained above and the same is true for the open subscheme $\mathrm{A}_d$. Fix $f \in \mathrm{W}_d(k)$. Then there exists 
   $x \in \dom(\varphi_f)$ with $\varphi_f$ étale at $x$ if and only if there exists a point $y \in X \setminus \mathrm{V}(f_0, \ldots, f_n)$ such that $\varphi_f$ is étale at $y$. 
   Indeed, the étale locus of $\varphi_f$ is open, so if it is non-empty it must intersect the non-empty open subset $X \setminus \mathrm{V}(f_0, \ldots, f_n)$ by irreducibility.
   In light of~\cite[Corollary 18.77]{wedhorn2}, 
   for any $x \in X \setminus \mathrm{V}(f_0, \ldots, f_n)$, the morphism $\theta_d$ is étale at $x$ if and only if 
   $(\theta_d)_f$ is étale at $x$. But by~\eqref{eq:6.1}, this is equivalent to $\varphi_f$ being étale at $x$. In conclusion, the fiber of $\mathrm{E}_d$ over $f$ is non-empty if and only if 
   $\varphi_f$ is étale at some point of its domain, thus establishing that the $k$-points of $\mathrm{U}_d$ have the claimed form.
 
   \textbf{Step 2:} Construction of $\mathrm{Y}_d$. We will define $\mathrm{Y}_d$ by endowing the set-theoretic image of a closed 
   subscheme $\mathrm{B}_d \incl \mathrm{P}_D \times_k \mathrm{W}_d$ under the second
   projection with the reduced subscheme structure. 
   To define $\mathrm{B}_d$, we introduce the same notations for $\mathrm{P}_D$ as we did for $\mathrm{P}_d$ in the proof of Lemma~\ref{lemma:6.1}. Pick a basis 
   $(\bar{O_1}, \ldots, \bar{O_M})$ of $\mathrm{S}(X)_D$, thus obtaining an identification 
   \begin{equation*}
    \mathrm{P}_D \cong \mathrm{Proj}(k[R_{01}, \ldots, R_{0M}, \ldots, R_{n1}, \ldots, R_{nM}]) \eqqcolon \mathrm{Proj}(k[\mathbf{R}]).
   \end{equation*}
   For $i = 0, \ldots, n$, let 
   \begin{equation*}
    L_i \coloneqq \sum_{j = 1}^M R_{ij}O_j(F_0, \ldots, F_n) \in k[\mathbf{R}, \mathbf{S}] \otimes_k \mathrm{S}(X)_{dD}.
   \end{equation*}
   Given $0 \leq i, j \leq n$, the element $L_i\bar{T_j} - L_j\bar{T_i}$ lies in $k[\mathbf{R}, \mathbf{S}] \otimes_k \mathrm{S}(X)_{dD + 1}$. Picking a 
   $k$-basis of $\mathrm{S}(X)_{dD + 1}$ (hence a $k[\mathbf{R}, \mathbf{S}]$-basis of the tensor product) and expanding these elements in this basis gives  
   coefficients $\beta_{ijl} \in k[\mathbf{R}, \mathbf{S}]$, bihomogeneous of degree $1$ in the variables of $\mathbf{R}$ and of degree $D$ in the variables 
   of $\mathbf{S}$. Denote the closed subscheme these coefficients cut out in $\mathrm{P}_D \times_k \mathrm{W}_d$ by $\mathrm{B}_d$. By the defining equations of $\mathrm{W}_d$, 
   this does not depend on the choice of representative of the $\bar{O}_j$. Since $\mathrm{P}_D$ is projective, it is proper, and so the second projection is closed, whence the image 
   of the underlying set of $\mathrm{B}_d$ in $\mathrm{W}_d$ is a closed subset. We endow it with the reduced subscheme structure and denote the resulting closed subscheme by 
   $\mathrm{Y}_d$.
   Let us now show that 
   \begin{equation*}
    \mathrm{Y}_d(k) = \{f \in \mathrm{W}_d(k) \mid \exists g \in \mathrm{P}_D(k) \forall 0 \leq i, j \leq n \colon g_i(f_0, \ldots, f_n)\bar{T_j} - g_j(f_0, \ldots, f_n)\bar{T_i} = 0\}.
   \end{equation*}
   For $f \in \mathrm{W}_d(k)$, consider the subspace 
   \begin{equation*}
    V_f \coloneqq \left\{(g_0, \ldots, g_n) \in (\mathrm{S}(X)_D)^{n + 1} \mid \forall 0 \leq i, j \leq n\colon g_i(f_0, \ldots, f_n)\bar{T_j} - g_j(f_0, \ldots, f_n)\bar{T_i} = 0\right\}
   \end{equation*}
   of $(\mathrm{S}(X)_D)^{n + 1}$. By construction, we have a natural identification
   \begin{equation*}
    (\mathrm{B}_d)_f \cong \P(V_f) \incl \mathrm{P}_D.
   \end{equation*}
    Using this, we see that $f \in \mathrm{Y}_d(k)$ if and only if $\P(V_f) \cong (\mathrm{B}_d)_f \neq \emptyset$. But $\P(V_f) \neq \emptyset$ if and only if it has a $k$-point. Indeed, 
   the existence of a $k$-point implies that the scheme is non-empty. Conversely, assume that $\P(V_f)$ does not have a $k$-point. The $k$-points of this scheme are equivalence classes of 
   non-zero elements of $V_f$. Hence $V_f = \{0\}$, so $\P(V_f) = \P(\{0\}) = \emptyset$.
   Finally, the existence of such a $k$-point is equivalent to the existence of some $g \in \mathrm{P}_D(k)$ with 
   \begin{equation*}
    g_i(f_0, \ldots, f_n)\bar{T_j} - g_j(f_0, \ldots, f_n)\bar{T_i} = 0
   \end{equation*}
   for all $0 \leq i, j \leq n$.
   
   \textbf{Step 3:} Computation of $\mathrm{H}_d(k)$. We define $\mathrm{H}_d$ as the scheme-theoretic intersection of $\mathrm{U}_d$ and $\mathrm{Y}_d$. Then $\mathrm{H}_d$ is quasiprojective, hence separated and of finite type, and reduced, since $\mathrm{Y}_d$ is reduced. By construction, it remains to show that 
   \begin{equation*}
    \mathrm{U}_d(k) \cap \mathrm{Y}_d(k) = \{f \in \mathrm{W}_d(k) \mid \varphi_f \in \Bir_{\leq d}(X)\}.
   \end{equation*}
   Assume first that $f \in \mathrm{W}_d(k)$ is such that $\varphi_f \in \Bir_{\leq d}(X)$. Then $\varphi_f$ induces an isomorphism $O_1 \overset{\sim}{\rightarrow} O_2$ between two non-empty open 
   subsets $O_1, O_2$ of $X$. In particular, $\varphi_f$ is étale at any point of $O_1 \subseteq \dom(\varphi_f)$, whence $f \in \mathrm{U}_d(k)$.
   Furthermore, by choice of $D$, there exists some $g \in \mathrm{W}_D(k) \subseteq \mathrm{P}_D(k)$ with $\varphi_g = \varphi_f^{-1}$. This implies that 
   $f \in \mathrm{Y}_d(k)$, as desired. Now assume conversely that $f \in \mathrm{U}_d(k) \cap \mathrm{Y}_d(k)$. Then $\varphi_f$ is étale at some point of its domain, 
   hence it is étale on a neighborhood of that point, so on some non-empty open subset. Hence it is flat and locally of finite presentation on this open subset, 
   so it follows from~\cite[Tag \href{https://stacks.math.columbia.edu/tag/01UA}{01UA}]{stacks-project} that it 
   is open on that subset. Hence the image of $\varphi_f$ contains a non-empty open subset and is therefore dense, which shows that $\varphi_f$ is dominant. Furthermore, 
   there exists some $g \in \mathrm{P}_D(k)$ with $g_i(f_0, \ldots, f_n)\bar{T_j} - g_j(f_0, \ldots, f_n)\bar{T_i} = 0$ for all $0 \leq i, j \leq n$. Let us show that in fact 
   $g \in \mathrm{W}_D(k)$. Let $r \in \mathrm{I}(X)$ be homogeneous. Since the embedding of $X$ into $\P^n_k$ is non-degenerate, it holds that $\bar{T_i} \neq 0$ for all 
   $i = 0, \ldots, n$. Furthermore, since $\varphi_f$ is dominant, the tuple
   \begin{equation*}
    (g_0(f_0, \ldots, f_n), \ldots, g_n(f_0, \ldots, f_n))
   \end{equation*}
   is not identically zero. Pick some $0 \leq i \leq n$ with $g_i(f_0, \ldots, f_n) \neq 0$. Then, the quotient 
   \begin{equation*}
    \frac{g_i(f_0, \ldots, f_n)}{\bar{T_i}} \in \mathrm{Frac}(\mathrm{S}(X))
   \end{equation*} 
   is well-defined and non-zero. More precisely, this quotient is well-defined once we have fixed representatives for $f$ and $g$. Changing these representatives changes the fraction by a non-zero scalar,
   which does not alter the non-vanishing of this quantity. In particular, $r(g_0(f_0, \ldots, f_n), \ldots, g_n(f_0, \ldots, f_n))$, viewed as an element of $\mathrm{Frac}(\mathrm{S}(X))$, is a 
   multiple of 
   \begin{equation*}
       r(\bar{T_0}, \ldots, \bar{T_n}) = 0.
   \end{equation*}
   However, evaluating $r$ at these polynomials defines an element of $\mathrm{S}(X)$, so the vanishing holds in this ring. Given that 
   \begin{equation*}
    r(g_0(f_0, \ldots, f_n), \ldots, g_n(f_0, \ldots, f_n)) = r(g_0, \ldots, g_n)(f_0, \ldots, f_n),
   \end{equation*}
   we deduce again from dominance of $\varphi_f$ that $r(g_0, \ldots, g_n) = 0$, as desired. Hence $g$ induces a rational map $\varphi_g$ on $X$, which can be composed with $\varphi_f$ from the right by dominance of $\varphi_f$.
   The equations $g_i(f_0, \ldots, f_n)\bar{T_j} - g_j(f_0, \ldots, f_n)\bar{T_i} = 0$ show that 
   $\varphi_g \circ \varphi_f$ represents the same rational map as $(\bar{T_0}, \ldots, \bar{T_n})$.
   This shows that $\varphi_g \circ \varphi_f = \id_X$ as rational 
   maps and therefore $\varphi_f \in \Bir(X)$. Given that $\varphi_f \in \Rat_{\leq d}(X)$, we conclude that $\varphi_f \in \Bir_{\leq d}(X)$, thereby completing the proof.
\end{proof}

The varieties $\mathrm{H}_d$ are, up to reduction, compatible with base change.
\begin{lemma}\label{lemma:2.9}
    Let $K$ be a field extension of $k$, and denote by $\mathrm{H}_d^K$ the varieties obtained by applying the construction above to $X_K \incl \P^n_K$. Then there is an isomorphism 
    \begin{equation*}
        ((\mathrm{H}_d)_K)_\mathrm{red} \cong \mathrm{H}_d^K
    \end{equation*}
    compatible with the maps $\pi_d$ and $\pi_d^K$. In particular, 
    \begin{equation*}
        \mathrm{H}_d(K) = \{f \in \mathrm{W}_d(K) \mid \varphi_f \in \Bir_{\leq d}(X_K)\}.
    \end{equation*}
\end{lemma}

\begin{proof}
    From the construction of $\mathrm{H}_d$, we see that the underlying sets of $(\mathrm{H}_d)_K$ and $\mathrm{H}_d^K$ are canonically the same. Note that this uses the fact that we can choose the integer $D$ from Theorem~\ref{thm:simishard} uniformly over all field extensions of $k$. Since each closed subset of a scheme has precisely one reduced subscheme structure, the lemma follows. 
\end{proof}

The remainder of this section is dedicated to showing that these notions behave well with respect to algebraic families of birational transformations. The following lemma is an adaptation of~\cite[Lemma 3.1]{regeta2024structurealgebraicfamiliesbirational}.
\begin{lemma}\label{lemma:algfam}
    Let $A$ be a $k$-variety and let 
    \begin{equation*}
        \theta \colon A \times_k X \dashrightarrow A \times_k X
    \end{equation*}
    be an $A$-rational map whose domain of definition surjects onto $A$. Assume further that for any $a \in A$, the induced rational map $\theta_a$ on the fibers over $a$ is birational. Then $\theta$ is an algebraic family of birational transformations parametrized by $A$.
\end{lemma}

\begin{proof}
    Let $U$ be the domain of definition of $\theta$. Denote by $E$ the étale locus of $\theta$, which is an open subscheme of $U$. Note that $U$ is flat and locally of finite type over the noetherian scheme $A$, which allows us to apply~\cite[Corollary 18.77]{wedhorn2}: for any $a \in A$, the morphism $\theta_a$ is birational, hence étale on a non-empty open subset, which shows that the fiber of $E$ over $a$ is non-empty. This implies that $E$ projects surjectively onto $A$. Next, let us show that 
    \begin{equation*}
        (\theta_a)|_{E_a} \colon E_a \to X_{\kappa(a)}
    \end{equation*}
    is an open embedding for all $a \in A$. By~\cite[Tag \href{https://stacks.math.columbia.edu/tag/025G}{025G}]{stacks-project}, this amounts to showing that $(\theta_a)|_{E_a}$ is a monomorphism. By~\cite[Tag \href{https://stacks.math.columbia.edu/tag/01L3}{01L3}]{stacks-project}, this is the same as proving that the corresponding diagonal morphism is an isomorphism. Write 
    \begin{align*}
        \Delta_a \colon E_a \to E_a \times_{X_{\kappa(a)}} E_a
    \end{align*}
    for this diagonal morphism. It is an open embedding by~\cite[Tag \href{https://stacks.math.columbia.edu/tag/02GE}{02GE}]{stacks-project} and a closed embedding since $\theta_a$ is separated. We only need to show that $\Delta_a$ is surjective. Let $C$ be the complement of the image of $\Delta_a$ and assume by way of contradiction that $C$ is non-empty. The projection $E_a \times_{X_{\kappa(a)}} E_a \to E_a$ is open, so the image of $C$ is non-empty and open in $E_a$. Since $E_a$ is irreducible as a non-empty open subset of the irreducible variety $X_{\kappa(a)}$, the image of $C$ contains the generic point of $E_a$. In particular, $C$ intersects the fiber over this generic point. However, the birationality of $\theta_a$ implies that this fiber consists only of the image of the generic point of $E_a$ under $\Delta_a$~\cite[Tag \href{https://stacks.math.columbia.edu/tag/0BAB}{0BAB}]{stacks-project}. This is the desired contradiction. 

    We deduce from the above that $\theta \colon E \to A \times_k X$ is an open embedding. Indeed, $\theta$ is étale and the above argument implies that it is universally injective by~\cite[Tag \href{https://stacks.math.columbia.edu/tag/01S4}{01S4}]{stacks-project}. Hence $\theta$ is an open embedding by~\cite[Tag \href{https://stacks.math.columbia.edu/tag/025G}{025G}]{stacks-project}. Furthermore, the image of $E$ under $\theta$ projects surjectively onto $A$, since the fiber over any $a \in A$ is non-empty by birationality of $\theta_a$ on $E_a$. Finally, both $E$ and its image under $\theta$ are dense in $A \times_k X$. Indeed, if $V$ is a non-empty open subset of $A \times_k X$, then there is some $a \in A$ such that $V_a \neq \emptyset$. Now $E_a$ and $V_a$ are non-empty open subsets of the integral scheme $X_{\kappa(a)}$, which shows that they intersect. Therefore $E$ is dense. The same argument works for the image of $E$ under $\theta$.
\end{proof}

\begin{proposition}\label{prop:2.7}
    For every $d \in \N_0$, the map $\pi_d \colon \mathrm{H}_d(k) \to \Bir(X)$ is a morphism in the sense of Definition~\ref{def:1.1}.
\end{proposition}

\begin{proof}
    In \textbf{Step 1} of the proof of Theorem~\ref{thm:locclosed}, we defined a morphism 
    \begin{equation*}
        \theta_d \colon \mathrm{A}_d \to \mathrm{W}_d \times_k X,
    \end{equation*}
    where $\mathrm{A}_d$ is an open subscheme of $\mathrm{W}_d \times_k X$. Let us show that the open subscheme 
    \begin{equation*}
        \mathrm{A}_d \cap (\mathrm{H}_d \times_k X) \subseteq \mathrm{H}_d \times_k X
    \end{equation*}
    is dense. Here, the intersection is taken in the scheme-theoretic sense. Let $U \subseteq \mathrm{H}_d \times_k X$ be a non-empty open subset. Then there exists $h \in \mathrm{H}_d$ such that the fiber of $U$ over $h$ is non-empty. This fiber is naturally isomorphic to an open subset of $X_{\kappa(h)}$. Hence, it suffices to show that 
    the fiber of $\mathrm{A}_d \cap (\mathrm{H}_d \times_k X)$ over each point $h \in \mathrm{H}_d$, which is identified with an open subset of $X_{\kappa(h)}$, is dense in $X_{\kappa(h)}$. Since $X_{\kappa(h)}$ is irreducible, it is enough to show that this scheme is non-empty. But this follows from Lemma~\ref{lemma:2.9} and the construction of $\mathrm{A}_d$.

    We proceed by noting that the restriction of the morphism $\theta_d$ to $\mathrm{A}_d \cap (\mathrm{H}_d \times_k X)$ has image in $\mathrm{H}_d \times_k X$. Indeed, this follows from $\theta_d$ being a morphism of $\mathrm{W}_d$-schemes. Therefore, we obtain a rational map 
    \begin{equation*}
        \theta_d \colon \mathrm{H}_d \times_k X \dashrightarrow \mathrm{H}_d \times_k X. 
    \end{equation*}
    Let us show that this rational map is an algebraic family of birational transformations parametrized by $\mathrm{H}_d$. The rational map is an $\mathrm{H}_d$-rational map, since $\theta_d$ is a $\mathrm{W}_d$-morphism. The argument of the previous paragraph shows that the domain of definition of $\theta_d$ surjects onto $\mathrm{H}_d$. Moreover, the induced map on any fiber is birational by construction of $\theta_d$, so the claim follows from Lemma~\ref{lemma:algfam}. Finally, the diagram~\eqref{eq:6.1} shows that the morphism induced by $\theta_d$ is precisely $\pi_d$.
\end{proof}

\begin{remark}
    Note that the assumption that $X$ is geometrically reduced implies that $A \times_k X$ is reduced for any variety $A$. Therefore, all rational maps that we consider are defined on reduced schemes, which makes the theory considerably simpler.
\end{remark}

\begin{proposition}\label{prop:2.9}
    Let $A$ be a variety over $k$ and let 
    \begin{equation*}
        \theta \colon A \times_k X \overset{\sim}{\dashrightarrow} A \times_k X
    \end{equation*}
    be an algebraic family of birational transformations of $X$. Then there exists a finite affine open cover $(A_i)_{i = 1}^n$ of $A$, as well as a family $(d_i)_{i = 1}^n$ of non-negative integers and morphisms $\rho_i \colon A_i \to \mathrm{H}_{d_i}$ such that 
    \begin{equation*}
        \rho_{\theta}|_{A_i(k)} = \pi_{d_i} \circ \rho_i(k)
    \end{equation*}
    for all $i = 1, \ldots, n$.
\end{proposition}

\begin{proof}
    Since $A$ is quasicompact, it suffices to provide an arbitrary open cover. Let $a \in A$ be any point and shrink $A$ to assume that $A = \Spec(R)$ is affine. Let $X_0 = X \cap \mathrm{D}_+(T_0) \eqqcolon \Spec(S)$, which is an affine open subset of $X$. Here, 
    \begin{equation*}
        S = (\mathrm{S}(X)_{\bar{T_0}})_0
    \end{equation*}
    is a finitely generated $k$-algebra, generated by $\bar{T_1}/\bar{T_0}, \ldots, \bar{T_n}/\bar{T_0}$.
    Since the embedding of $X$ into projective space is non-degenerate, $X_0$ is non-empty. By appropriately restricting $\theta$, it induces a morphism of a distinguished open subset $\mathrm{D}(t) \subseteq A \times_k X_0$ into $A \times_k X_0$, where 
    \begin{equation*}
        t \in R \otimes_k S = \Gamma(A \times_k X_0, \mathcal{O}_{A \times_k X_0}).
    \end{equation*}
    We may further assume that $\mathrm{D}(t)$ intersects the fiber of $A \times_k X_0$ over $a$ non-trivially. Consider the morphism $\mathrm{D}(t) \to X_0$, given by composing the morphism constructed above with the second projection. It corresponds to a homomorphism of $k$-algebras $S \to (R \otimes_k S)_t$. Since $S$ is finitely generated by $n$ elements, this homomorphism is determined by $n$ elements $p_1, \ldots, p_n \in (R \otimes_k S)_t$. By construction, composing with the inclusion $X_0 \incl X$ is then the morphism described by $[1 : p_1 :\ldots : p_n]$. Multiplying by a suitable power of $t$, say $t^m \eqqcolon q_0$ for $m \geq 1$, this morphism is the same as the one given by $[q_0 : \ldots :q_n]$, where 
    \begin{equation*}
        q_i \coloneqq t^mp_i \in R \otimes_k S
    \end{equation*} 
    for $1 \leq i \leq n$. We may view the $q_i$ as polynomials in the generators of $S$ with coefficients in $R$ and homogenize them with respect to $\bar{T_0}$, yielding a projective tuple $[f_0 : \ldots : f_n]$ with $f_i \in R \otimes_k \mathrm{S}(X)_d$. By choice of $t$, the image of $f_0$ in $\kappa(a) \otimes_k \mathrm{S}(X)_d$ is non-zero, so we may shrink $A$ further to assume that this is true for any point of $A$. Then this tuple gives a morphism $\rho \colon A \to \mathrm{P}_d$. In fact, this morphism has image in $\mathrm{H}_d$. To see this, note that for any point of $A$, the morphism induced on the fibers is the same as the morphism induced by $\theta$, which is birational. The claim then follows from Lemma~\ref{lemma:2.9}. Since $A$ is reduced, $\rho$ factors through $\mathrm{H}_d \incl 
    \mathrm{P}_d$. Finally, it is clear from the construction that $\rho_\theta$ factors as claimed.
\end{proof}

\begin{corollary}\hfill
    \begin{enumerate}
        \item The Zariski topology on $\Bir(X)$ is the finest topology such that all maps 
        \begin{equation*}
            \pi_d \colon \mathrm{H}_d(k) \to \Bir(X)
        \end{equation*}
        are continuous with respect to the Zariski topology on $\mathrm{H}_d(k)$.
        \item A subset $O \subseteq \Bir(X)$ is open in the Zariski topology if and only if $O \cap \Bir_{\leq d}(X)$ is open in the quotient topology induced by 
        \begin{equation*}
            \pi_d \colon \mathrm{H}_d(k) \to \Bir_{\leq d}(X)
        \end{equation*}
        for all $d \geq 0$.
    \end{enumerate}
\end{corollary}

\begin{proof}\hfill
    \begin{enumerate}
        \item Each $\pi_d$ is a morphism by Proposition~\ref{prop:2.7} and thus continuous by the definition of the Zariski topology on $\Bir(X)$. Hence, the finest topology making all $\pi_d$ continuous contains the Zariski topology.
        Conversely, let $A$ be any variety, and let $\rho \colon A(k) \to \Bir(X)$ be any morphism. By Proposition~\ref{prop:2.9}, we can write $\rho = \pi_{d_i} \circ \rho_i(k)$ locally on $A$, where $\rho_i \colon A_i \to \mathrm{H}_{d_i}$ is a morphism. Any morphism induces a Zariski-continuous map on $k$-points, so if all $\pi_d$ are continuous with respect to a topology on $\Bir(X)$, then so are all morphisms. This shows that the finest topology that makes all $\pi_d$ continuous is contained in the Zariski topology.
        \item If $O$ is open, then so is $O \cap \Bir_{\leq d}(X)$ for all $d$. For the converse, if all sets $O \cap \Bir_{\leq d}(X)$ are open, then so are all preimages of $O$ under the maps $\pi_d$. In light of the previous point, we deduce that $O$ is open.\qedhere
    \end{enumerate}
\end{proof}
\section{The Euclidean Topology on \texorpdfstring{$\Bir(X)$}{Bir(X)}}\label{section:6}

Let $k$ be a local field and let $X$ be a geometrically integral projective $k$-variety, with a non-degenerate embedding $X \incl \P^n$.
Our goal is to use the results from the previous section to define a topology on $\Bir(X)$, called the euclidean topology. The general strategy 
is as in~\cite[Section 5]{Blanc_2013}. 

To define this topology, we first need the euclidean topology on $k$-varieties. To avoid ambiguities, let us briefly name our topological conventions. A topological space is quasicompact if any open cover admits a finite subcover and compact if it is quasicompact and Hausdorff. A topological space is locally compact if every point has a quasicompact neighborhood. Note that locally compact spaces need not be Hausdorff, but all locally compact spaces that we consider will be Hausdorff.
\begin{proposition}\cite[Proposition 3.1]{Conrad2012}\label{thm:4.1}
    For each locally finite type $k$-scheme $Y$, there exists a unique topology on $Y(k)$ such that the following conditions are satisfied:
    \begin{enumerate}
        \item The construction is functorial, meaning that for any morphism $Y \to Y'$ of locally finite type $k$-schemes, the induced map $Y(k) \to Y'(k)$ is continuous.
        \item The topology on $\A^1(k) = k$ is the topology induced by the field norm.
        \item The topology is compatible with fiber products, in the sense that for all locally finite type $k$-schemes $Y_1$ and $Y_2$, the topology on 
        $(Y_1 \times Y_2)(k) = Y_1(k) \times Y_2(k)$ is the product topology of the two factors.
        \item If $U \incl Y$ is an open embedding of locally finite type $k$-schemes, then the induced map $U(k) \to Y(k)$ is an open embedding in the topological sense.  
        \item If $Z \incl Y$ is a closed embedding of locally finite type $k$-schemes, then the induced map $Z(k) \to Y(k)$ is a topological embedding.
    \end{enumerate}
    Moreover, $Y(k)$ is locally compact and if $Y$ is separated, then $Y(k)$ is Hausdorff.
\end{proposition}
We call this topology the \emph{euclidean topology}. This terminology is not quite standard. Instead, some authors call this topology the \emph{strong topology}. It also satisfies the following properties:
\begin{corollary}\label{cor:4.2}
    The euclidean topology on locally finite type schemes over $k$ has the following properties:
    \begin{enumerate}
        \item If $Z \incl Y$ is a closed embedding of locally finite type $k$-schemes, then the induced map $Z(k) \to Y(k)$ is a closed embedding in the topological sense.
        \item For any locally finite type $k$-scheme $Y$, the euclidean topology on $Y(k)$ is at least as fine as the Zariski topology on $Y(k)$.
        \item If $Y$ is a projective $k$-scheme, then $Y(k)$ is compact.
    \end{enumerate}
\end{corollary}

\begin{proof}\hfill
    \begin{enumerate}
        \item Let $U \coloneqq Y \setminus Z$ be the open complement of $Z$. Since $k$ is a field, it holds that $Y(k) = U(k) \cup Z(k)$, and the union is disjoint. Therefore, given that $U(k)$ is open in the euclidean topology, $Z(k)$ is closed.
        \item The statement is true for $\A^n$. Indeed, Zariski-closed subsets of $k^n$ are zero sets of polynomials. Since $k$ is a normed field, these zero sets are the preimages under euclidean-continuous functions $k^n \to k$ of the euclidean-closed subset $\{0\} \subseteq k$, hence themselves euclidean-closed. Any finite type affine $k$-scheme $Y$ is a closed subscheme of some $\A^n$, with the Zariski topology on $Y(k)$ being the subspace topology of the Zariski topology on $k^n$. Since the inclusion $Y(k) \subseteq k^n$ is a closed embedding in the euclidean topology as well, it follows that the euclidean topology on $Y(k)$ is at least as fine as the Zariski topology. Finally, an arbitrary locally finite type $k$-scheme admits an open cover by affine finite type $k$-schemes, inducing an open cover on the $k$-points both in the Zariski and the euclidean topologies. Hence the claim follows.
        \item Since closed subsets of compact sets are again compact, it suffices to show the statement for $\P^n$. There is a euclidean-continuous surjection 
        \begin{equation*}
            \{(x_0, \ldots, x_n) \in k^{n + 1} \mid \max_{0 \leq i \leq n} |x_i| = 1\} \twoheadrightarrow (k^{n + 1} \setminus \{0\})/k^\times = \P^n(k),
        \end{equation*}
        and the domain is compact since $k$ is a local field. Continuous images of quasicompact sets are quasicompact, and $\P^n$ is separated, so the euclidean topology on $\P^n(k)$ is Hausdorff. \qedhere
    \end{enumerate}
\end{proof}

We deduce immediately that $\mathrm{W}_d(k)$ is a compact space.
By Theorem~\ref{thm:locclosed}, $\mathrm{H}_d$ is Zariski-locally closed in 
$\mathrm{W}_d$. Therefore, $\mathrm{H}_d(k)$ is a locally compact Hausdorff space in the euclidean topology. 

\begin{definition}
    For $d \in \N_0$, define on $\Rat_{\leq d}(X) \subseteq \Rat(X)$ the euclidean topology as the 
    quotient topology with respect to the surjective map $\pi_d \colon \mathrm{W}_d(k) \to 
    \Rat_{\leq d}(X)$ and the euclidean topology on $\mathrm{W}_d(k)$. On the subset $\Bir_{\leq d}(X) \subseteq \Rat_{\leq d}(X)$, we then have the subspace 
    topology.
    Since $(\Bir_{\leq d}(X))_{d \in \N_0}$ is an ascending chain of subsets whose union is $\Bir(X)$, we obtain a topology on $\Bir(X)$, in which a subset 
    is open (respectively closed) if and only if the intersection with each $\Bir_{\leq d}(X)$ is open (respectively closed). This topology is called the \emph{euclidean topology} on $\Bir(X)$.
\end{definition}

Up to this point, we have always been working with a projective variety and a fixed embedding. It follows from Corollary~\ref{cor:3.19} below that different choices of embedding produce the same topology.

\begin{proposition}\label{prop:main}
    Let $d \in \N_0$. The map
    \begin{equation*} 
        \pi_d \colon \mathrm{W}_d(k) \to \Rat_{\leq d}(X)
    \end{equation*}
    is proper. In particular, the map $\pi_d \colon \mathrm{H}_d(k) \to \Bir_{\leq d}(X)$ is proper and 
    $\Bir_{\leq d}(X)$ is a locally compact Hausdorff space. 
\end{proposition}

\begin{proof}
    Since $\mathrm{H}_d(k) = \pi_d^{-1}[\Bir_{\leq d}(X)]$ by Theorem~\ref{thm:locclosed}, the first statement implies the second by~\cite[Chapter I, §10.4, Proposition 9]{bourbaki}.
    By definition, $\Rat_{\leq d}(X)$ is the quotient space of $\mathrm{W}_d(k)$ by the equivalence relation 
    \begin{equation*}
        R := \{(f, g) \in \mathrm{W}_d(k) \times \mathrm{W}_d(k) \mid \pi_d(f) = \pi_d(g)\}.
    \end{equation*}
    In light of~\cite[Chapter I, §10.4, Proposition 8]{bourbaki}, it is enough to show that $R$ is closed in the product topology of 
    $\mathrm{W}_d(k) \times \mathrm{W}_d(k)$.
    Note that $\pi_d(f) = \pi_d(g)$ is equivalent to $f_ig_j = f_jg_i$ for all $0 \leq i, j \leq n$, so 
    $R$ is closed in the Zariski topology of $\mathrm{W}_d(k) \times \mathrm{W}_d(k)$. Hence it is also closed in the euclidean topology of $\mathrm{W}_d(k) \times \mathrm{W}_d(k)$. 
    This is the product topology of the euclidean topology by Proposition~\ref{thm:4.1}.
\end{proof}

Since proper maps are closed, the proposition also implies that $\pi_d \colon \mathrm{H}_d(k) \to \Bir_{\leq d}(X)$ is a quotient map.

\begin{remark}
    For $X = \P^n$, the above result is~\cite[Lemma 5.4]{Blanc_2013}. The proof they give applies to any $X$ for which $\mathrm{S}(X)$ is a unique factorization domain. Since $\mathrm{S}(X)$ is not an isomorphism invariant, this raises the question whether one could always choose a projective embedding of $X$ such that $\mathrm{S}(X)$ is a unique factorization domain. In fact, this cannot be done. Assume that $k$ is algebraically closed. Projective varieties of positive dimension which can be embedded with homogeneous coordinate ring a unique factorization domain have divisor class group isomorphic to $\Z$~\cite[Exercise II.6.3.(c)]{hartshorne}. Consider, for example, a smooth projective curve $C$ of genus at least $1$ over $k$. By~\cite[Tag \href{https://stacks.math.columbia.edu/tag/0C1Z}{0C1Z}]{stacks-project}, the class group of $C$ has infinite torsion subgroup, which means that it cannot be finitely generated, let alone isomorphic to $\Z$.
    
    Since the class group is not a birational invariant, we could ask if we can find a birational model of our variety which can be embedded with homogeneous coordinate ring a unique factorization domain. This is also not the case. Indeed, from~\cite[Proposition 11.42]{wedhorn}, we see that finite generation of the class group is a birational invariant, so our curve above also disproves this conjecture.
\end{remark}

\begin{corollary}\label{cor:7.1}
    For any $d \in \N_0$, the inclusion map $\iota \colon \Bir_{\leq d}(X) \incl \Bir_{\leq d + 1}(X)$ is continuous and closed. In particular, it is a homeomorphism onto its image.
\end{corollary}

\begin{proof}
    Recall from Section~\ref{section:5} that we have a closed embedding $\mathrm{W}_d \incl \mathrm{W}_{d + 1}$. We claim that this closed embedding induces a closed and continuous map  
    \begin{align*}
        \hat{\iota} \colon \mathrm{H}_d(k) &\to \mathrm{H}_{d + 1}(k) \\
        [f_0: \ldots : f_n] &\mapsto [\bar{T_0}f_0 : \ldots : \bar{T_0}f_n]. 
    \end{align*}
    Indeed, since multiplication by $\bar{T_0}$ does not change the induced rational map, the map is well-defined and its image is the image of $\mathrm{W}_d(k)$ intersected with 
    $\mathrm{H}_{d + 1}(k)$, hence closed. Since the map is a closed embedding of $\mathrm{W}_d$ into $\mathrm{W}_{d + 1}$, this implies that $\hat{\iota}$ is closed and continuous.
    Furthermore, we have the following commutative diagram:
    \begin{equation*}
        \begin{tikzcd}
            \mathrm{H}_d(k) \arrow{r}{\hat{\iota}}\arrow{d}{\pi_d} & \mathrm{H}_{d + 1}(k)\arrow{d}{\pi_{d + 1}} \\
            \Bir_{\leq d}(X) \arrow{r}{\iota} & \Bir_{\leq d + 1}(X).
        \end{tikzcd}
    \end{equation*}
    Since $\pi_d$ is a quotient map, any map with source $\Bir_{\leq d}(X)$ is continuous if and only if the map obtained by 
    precomposing with $\pi_d$ is continuous. By the commutative diagram above, $\iota \circ \pi_d = \pi_{d + 1} \circ \hat{\iota}$, 
    which is continuous, as desired. Now let $C \subseteq \Bir_{\leq d}(X)$ be closed. Since $\pi_d$ is surjective, we have that 
    $C = \pi_d[\pi_d^{-1}[C]]$, and $\pi_d^{-1}[C]$ is closed by continuity. We deduce that 
    \begin{equation*}
        \iota[C] = \iota[\pi_d[\pi_d^{-1}[C]]] = (\pi_{d + 1} \circ \hat{\iota})[\pi_d^{-1}[C]],
    \end{equation*}
    which is closed since $\pi_{d + 1} \circ \hat{\iota}$ is closed by Proposition~\ref{prop:main}.
\end{proof}

Note that the above implies that the topology on $\Bir_{\leq d}(X)$ as a subspace of $\Bir(X)$ 
agrees with the topology on $\Bir_{\leq d}(X)$ as a subset of $\Rat_{\leq d}(X)$.

\begin{proposition}
    The inversion $\Bir(X) \to \Bir(X)$ is a homeomorphism.
\end{proposition}

\begin{proof}
    Since the inversion is an involution, it suffices to show that it is continuous. It is enough to show that the restriction of the 
    inversion to $\Bir_{\leq d}(X)$ for each $d \in \N_0$ is continuous. Fix $d \in \N_0$. By Theorem~\ref{thm:simishard}, there is some 
    $D \in \N$ such that the inversion restricts to a map $\mathrm{inv} \colon \Bir_{\leq d}(X) \to \Bir_{\leq D}(X)$. In the following, we use the 
    notation introduced in the proof of Theorem~\ref{thm:locclosed}. Denote $p_2 \colon \mathrm{P}_D(k) \times \mathrm{W}_d(k) \to \mathrm{W}_d(k)$ the projection 
    onto the second factor. This is a closed map since $\mathrm{P}_D(k)$ is compact and the target $\mathrm{W}_d(k)$ is Hausdorff. Since $\mathrm{B}_d(k)$ is a closed subset of 
    $\mathrm{P}_D(k) \times \mathrm{W}_d(k)$, the restriction of $p_2$ to $\mathrm{B}_d(k)$ is still a closed map.
    Note further 
    that $(p_2|_{\mathrm{B}_d(k)})^{-1}[\mathrm{H}_d(k)] = L$, where 
    \begin{equation*}
        L := \mathrm{B}_d(k) \cap (\mathrm{P}_D(k) \times U_d(k)) \subseteq \mathrm{P}_D(k) \times \mathrm{W}_d(k),
    \end{equation*}
    which is a locally closed subset. The restriction of $p_2$ to a map $\eta_2 \colon L \to \mathrm{H}_d(k)$ is then also a closed map. Furthermore, we 
    denote the projection onto the first factor as $\eta_1 \colon L \to \mathrm{H}_D(k)$. As proven in \textbf{Step 3} of the proof of Theorem~\ref{thm:locclosed}, if 
    $(g, f) \in L$, then $g \in \mathrm{W}_D(k)$. Since the inverse of any birational map is birational, this implies that the first projection does in fact map $L$ into $\mathrm{H}_D(k)$.
    The above construction is summarized in the following commutative diagram:
    \begin{equation*}
        \begin{tikzcd}
            & L \arrow[swap]{dl}{\eta_1}\arrow{dr}{\eta_2} \\
            \mathrm{H}_{D}(k)\arrow[swap]{d}{\pi_D} & & \mathrm{H}_d(k)\arrow{d}{\pi_d} \\
            \Bir_{\leq D}(X) & & \Bir_{\leq d}(X) \arrow{ll}{\mathrm{inv}}.
        \end{tikzcd}
    \end{equation*}
    Now let $F \subseteq \Bir_{\leq D}(X)$ be closed. Observe that 
    \begin{equation*}
        \eta_2[(\pi_D \circ \eta_1)^{-1}[F]] = (\mathrm{inv} \circ \pi_d)^{-1}[F] = \pi_d^{-1}[\mathrm{inv}^{-1}[F]].
    \end{equation*}
    Since $\eta_2$ is a closed map, the set on the left-hand side is closed. Given that $\pi_d$ is a quotient map,
    this implies that $\mathrm{inv}^{-1}[F]$ is closed, as desired.
\end{proof}

Our next goal is to show that the group multiplication is continuous. For this, we need a general topological result.

\begin{theorem}\cite[Theorem 3.3]{LAWSON2024108973}\label{lemma:tophelp}
    Let $Y$ be a topological space and let $(Y_n)_{n \in \N}$ be an ascending chain of subsets of $Y$ which cover $Y$. Assume that for each $n \in \N$ the subspace $Y_n$ is 
    locally compact and Hausdorff. Further assume that a subset $O \subseteq Y$ is open if and only if $O \cap Y_n$ is open in $Y_n$ for all $n \in \N$. 
    Then a subset $U \subseteq Y \times Y$ is open
    if and only if $U \cap (Y_m \times Y_n)$ is open in $Y_m \times Y_n$ for all $(m, n) \in \N^2$. 
\end{theorem}

\begin{proposition}
    The group multiplication 
    \begin{equation*}
        \Bir(X) \times \Bir(X) \to \Bir(X)
    \end{equation*}
    is continuous.
\end{proposition}

\begin{proof}
    By Theorem~\ref{lemma:tophelp}, it suffices to show that the restriction of the multiplication to the subsets 
    $\Bir_{\leq d_1}(X) \times \Bir_{\leq d_2}(X)$ for $d_1, d_2 \in \N_0$ is continuous. Given $d_1, d_2 \in \N_0$, the group multiplication restricts to a map 
    \begin{equation*}
        \chi \colon \Bir_{\leq d_1}(X) \times \Bir_{\leq d_2}(X) \to \Bir_{\leq d_1d_2}(X).
    \end{equation*}
    Consider the continuous map 
    \begin{align*}
        \hat{\chi} \colon \mathrm{H}_{d_1}(k) \times \mathrm{H}_{d_2}(k) &\to \mathrm{H}_{d_1d_2}(k) \\
        ([f_0: \ldots : f_n], [g_0: \ldots : g_n]) &\mapsto [f_0(g_0, \ldots, g_n) : \ldots : f_n(g_0, \ldots, g_n)].
    \end{align*}
    We then have the following commutative diagram:
    \begin{equation*}
        \begin{tikzcd}
            \mathrm{H}_{d_1}(k) \times \mathrm{H}_{d_2}(k) \arrow{r}{\hat{\chi}}\arrow{d}{\pi_{d_1} \times \pi_{d_2}} & \mathrm{H}_{d_1d_2}(k)\arrow{d}{\pi_{d_1d_2}} \\
            \Bir_{\leq d_1}(X) \times \Bir_{\leq d_2}(X) \arrow{r}{\chi} & \Bir_{\leq d_1d_2}(X).
        \end{tikzcd}
    \end{equation*}
    The map $\pi_{d_1} \times \pi_{d_2}$ is surjective, continuous and proper by Proposition~\ref{prop:main} and~\cite[Chapter I, §10.1, Proposition 4]{bourbaki}. Therefore, it is a quotient map. 
    Hence the continuity of 
    \begin{equation*}
        \chi \circ (\pi_{d_1} \times \pi_{d_2}) = \pi_{d_1d_2}\circ \hat{\chi}
    \end{equation*}
    implies the continuity of $\chi$.
\end{proof}

\begin{corollary}\label{cor:4.7}
    $\Bir(X)$, when endowed with the euclidean topology, is a topological group.
\end{corollary}

\begin{proposition}\label{prop:4.8}
    $\Bir(X)$ is Hausdorff.
\end{proposition}

\begin{proof}
    It suffices to show that $\{\id\} \subseteq \Bir(X)$ is closed. Indeed, assuming this, the preimage of $\{\id\}$ under the continuous map 
    \begin{align*}
        \Bir(X) \times \Bir(X) &\to \Bir(X) \\
        (\varphi, \psi) &\mapsto \varphi \circ \psi^{-1}
    \end{align*}
    is closed. This preimage is precisely the diagonal, and the diagonal of a topological space is closed if and only if the space is Hausdorff. Note that 
    $\id \in \Bir_{\leq 1}(X)$, so in view of Corollary~\ref{cor:7.1}, it suffices to show that $\{\id\}$ is closed in $\Bir_{\leq 1}(X)$. But this follows from $\Bir_{\leq 1}(X)$
    being Hausdorff (Proposition~\ref{prop:main}).
\end{proof}

Let us establish some elementary topological properties of $\Bir(X)$. Recall the concept of a sequential topological space.  

\begin{definition}
    Let $Y$ be a topological space. 
    \begin{enumerate}
        \item A subset $C \subseteq Y$ is called \emph{sequentially closed} if for any sequence $(y_n)_{n \in \N}$ with terms in $C$, all limits in $Y$ lie in $C$.
        \item A subset $O \subseteq Y$ is called \emph{sequentially open} if $Y \setminus O$ is sequentially closed.
        \item $Y$ is called \emph{sequential} if every sequentially closed subset is closed.
    \end{enumerate}
\end{definition}

All properties of sequential spaces we use in the following proposition are elementary and can be found for instance in~\cite[Section 1.6]{engelking}.

\begin{proposition}
    $\Bir(X)$ is a sequential space.
\end{proposition}

\begin{proof}
    Since $k^{n + 1} \setminus \{0\}$ is a metric space,
    it follows that $\P^n(k)$ is a sequential space for any $n \in \N_0$. Hence $\mathrm{P}_d(k)$ is sequential, and thus also 
    the locally closed subspace $\mathrm{H}_d(k)$ 
    for any $d \in \N_0$. Therefore the quotient $\Bir_{\leq d}(X)$ is a sequential space. Now let $C \subseteq \Bir(X)$ be sequentially closed, and fix 
    $d \in \N_0$. Note that $C \cap \Bir_{\leq d}(X)$ is sequentially closed in $\Bir_{\leq d}(X)$. Indeed, if $(\varphi_n)_{n \in \N}$ is a sequence in $C \cap \Bir_{\leq d}(X)$ which 
    converges in $\Bir_{\leq d}(X)$ to some $\varphi$ (which must then lie in $\Bir_{\leq d}(X)$), then $(\varphi_n)_{n \in \N}$ also converges when considered as a sequence in $\Bir(X)$. 
    Since $C$ is sequentially closed, it follows that $\varphi \in C$, hence $\varphi \in C \cap \Bir_{\leq d}(X)$. Since $\Bir_{\leq d}(X)$ is sequential, it follows that $C \cap \Bir_{\leq d}(X)$ 
    is closed in $\Bir_{\leq d}(X)$. Since $d$ was arbitrary, we conclude that $C$ is closed.
\end{proof}

\begin{proposition}\label{prop:7.compact}
    Let $C \subseteq \Bir(X)$ be a compact set. Then there exists $d \in \N_0$ with 
    $C \subseteq \Bir_{\leq d}(X)$.
\end{proposition}

\begin{proof}
    Suppose that $C \not\subseteq \Bir_{\leq d}(X)$ for all $d \in \N_0$. We will construct a 
    closed subset of $C$ that is not compact, which will imply that $C$ is not compact.
    For each $d \in \N_0$, pick some $\varphi_d \in C \setminus \Bir_{\leq d}(X)$ and let 
    \begin{equation*}
        A := \{\varphi_d \mid d \in \N_0\}.
    \end{equation*}
    By construction, $A$ is infinite and for each $d \in \N_0$ it holds that $\Bir_{\leq d}(X) \cap A$ is finite. By Proposition~\ref{prop:main}, $\Bir_{\leq d}(X)$ is Hausdorff, and 
    hence finite sets are closed. This shows that $A$ is a closed subset of $\Bir(X)$, and therefore also of $C$. On the other hand, for any subset $B \subseteq A$, the 
    intersection $\Bir_{\leq d}(X) \cap B$ is a subset of a finite set, hence finite and thus closed. This shows that any subset of $A$ is closed, meaning that $A$ is discrete. 
    Given that $A$ is infinite, it cannot be compact, as the singletons form an infinite open cover without a finite subcover.
\end{proof}

\begin{corollary}
    Any convergent sequence in $\Bir(X)$ lies in $\Bir_{\leq d}(X)$ for some $d \in \N_0$.
\end{corollary}

\begin{proof}
    If $(\varphi_i)_{i \in \N}$ is a sequence in $\Bir(X)$ converging to $\varphi$, then the set 
    \begin{equation*}
        \{\varphi_i \mid i \in \N\} \cup \{\varphi\}
    \end{equation*}
    is compact, so the corollary follows from Proposition~\ref{prop:7.compact}.
\end{proof}

We conclude by giving a characterization of the euclidean topology in terms of morphisms.

\begin{theorem}\label{thm:4.10}
    The euclidean topology is the finest topology on $\Bir(X)$ such that for any variety $A$, any morphism $\rho \colon A(k) \to \Bir(X)$ is continuous 
    when $A(k)$ is endowed with the euclidean topology.
\end{theorem}

\begin{proof}
    To see that any morphism is continuous when $\Bir(X)$ is endowed with the euclidean topology, we use Proposition~\ref{prop:2.9}: 
    we may find an open affine cover $(A_i)_{i \in I}$ of $A$, as well as a family $(d_i)_{i \in I}$ of non-negative integers and a family $(\rho_i)_{i \in I}$ of 
    morphisms $\rho_i \colon A_i \to \mathrm{H}_{d_i}$ such that 
    \begin{equation*}
        \rho|_{A_i(k)} = \pi_{d_i} \circ \rho_i(k).
    \end{equation*}
    The map $\rho_i(k)$ remains continuous when both $A_i(k)$ and $\mathrm{H}_{d_i}(k)$ are endowed with the euclidean topology by the functoriality statement of Proposition~\ref{thm:4.1}. Furthermore, $\pi_{d_i}$ is continuous by definition, so $\rho$ is continuous with respect to the euclidean topology on an open cover, hence continuous on $A(k)$. This shows that the euclidean topology is contained in the finest topology making all morphisms continuous. 
    
    Conversely, by construction, the euclidean topology on $\Bir(X)$ is the 
    finest topology such that all maps $\pi_d$ are continuous with respect to the euclidean topology on $\mathrm{H}_d(k)$. Since $\pi_d$ is a morphism 
    by Proposition~\ref{prop:2.7}, it follows that the finest topology making all morphisms continuous is contained in the euclidean topology. This finishes the proof. 
\end{proof}

\begin{corollary}\label{cor:3.19}
    Let $Y \incl \P^m$ be a geometrically integral projective variety with a non-degenerate projective embedding and let $\varphi \colon X \dashrightarrow Y$ be a birational map. Then conjugation by $\varphi$ induces a homeomorphism $\Bir(X) \to \Bir(Y)$ when both groups are equipped with the respective euclidean topologies. In particular, the euclidean topology on $\Bir(X)$ is independent of the choice of projective embedding.
\end{corollary}

\begin{proof}
    By symmetry, it suffices to show that conjugation by $\varphi$ is continuous. Let $A$ be any $k$-variety and let \begin{equation*}
        \theta \colon A \times X \dashrightarrow A \times X
    \end{equation*} 
    be an algebraic family of birational transformations. Then 
    \begin{equation*}
        (\id_A \times \varphi) \circ \theta \circ (\id_A \times \varphi^{-1}) \colon A \times Y \dashrightarrow A \times Y
    \end{equation*}
    satisfies the hypotheses of Lemma~\ref{lemma:algfam} and is therefore an algebraic family. The morphism it induces is the composition of $\rho_\theta$ and conjugation by $\varphi$. Since $\theta$ was arbitrary, Theorem~\ref{thm:4.10} implies that conjugation by $\varphi$ is continuous.
\end{proof}

\printbibliography[heading = bibintoc, title = {References}]

@article{regeta2024structurealgebraicfamiliesbirational,
title = {The structure of algebraic families of birational transformations},
journal = {Adv. Math.},
volume = {476},
pages = {110354},
year = {2025},
issn = {0001-8708},
doi = {10.1016/j.aim.2025.110354},
author = {Andriy Regeta and Christian Urech and Immanuel {van Santen}}
}

@article{Blanc_2013,
   title={Topologies and structures of the Cremona groups},
   volume={178},
   ISSN={0003-486X},
   DOI={10.4007/annals.2013.178.3.8},
   number={3},
   journal={Ann. of Math.},
   publisher={Annals of Mathematics},
   author={Blanc, Jérémy and Furter, Jean-Philippe},
   year={2013},
   pages={1173 -- 1198} }

@book{wedhorn,
    title     = {Algebraic Geometry I: Schemes},
    author    = {Ulrich Görtz and Torsten Wedhorn},
    year      = {2020},
    publisher = {Springer Spektrum}}

@book{wedhorn2,
    title     = {Algebraic Geometry II: Cohomology of Schemes},
    author    = {Ulrich Görtz and Torsten Wedhorn},
    year      = {2023},
    publisher = {Springer Spektrum}}

@book{bourbaki,
      title = {General Topology},
      subtitle = {Chapters 1 -- 4},
      author = {Nicolas Bourbaki}, 
      year = {1995},
      publisher = {Springer Berlin, Heidelberg}}

@article{HS17,
   title={Bounds on degrees of birational maps with arithmetically Cohen–Macaulay graphs},
   volume={478},
   ISSN={0021-8693},
   DOI={10.1016/j.jalgebra.2017.01.010},
   journal={J. Algebra},
   publisher={Elsevier BV},
   author={Hassanzadeh, S. H. and Simis, A.},
   year={2017},
   month=may, pages={220 -- 236} }

@article{dem70,
     author = {Demazure, Michel},
     title = {Sous-groupes alg\'ebriques de rang maximum du groupe de {Cremona}},
     journal = {Ann. Sci. Éc. Norm. Supér.},
     pages = {507 -- 588},
     year = {1970},
     publisher = {Elsevier},
     volume = {4e s{\'e}rie, 3},
     number = {4},
     doi = {10.24033/asens.1201},
     zbl = {0223.14009},
     mrnumber = {284446},
}

@incollection{ser10,
     author = {Serre, Jean-Pierre},
     title = {Le groupe de {Cremona} et ses sous-groupes finis},
     booktitle = {S\'eminaire Bourbaki : volume 2008/2009 expos\'es 997--1011},
     series = {Ast\'erisque},
     note = {talk:1000},
     pages = {75 -- 100},
     year = {2010},
     publisher = {Soci\'et\'e math\'ematique de France},
     number = {332},
     mrnumber = {2648675},
     zbl = {1257.14012},
     url = {https://www.numdam.org/item/AST_2010__332__75_0/}
}

@book{engelking,
    title     = {General Topology},
    subtitle = {Revised and completed edition},
    author    = {Ryszard Engelking},
    year      = {1989},
    publisher = {Heldermann Verlag Berlin}}

@article{LAWSON2024108973,
title = {Spaces determined by countably many locally compact subspaces},
journal = {Topology Appl.},
volume = {354},
pages = {108973},
year = {2024},
issn = {0166-8641},
doi = {10.1016/j.topol.2024.108973},
author = {Jimmie Lawson and Xiaoquan Xu}
}

@online{stacks-project,
  author       = {{The Stacks Project Authors}},
  title        = {The Stacks Project},
  url = {https://stacks.math.columbia.edu},
  year         = {2026},
  shorthand = {Stacks}
}

@article{Conrad2012,
    author       = {Conrad, Brian},
    title        = {Weil and Grothendieck approaches to adelic points},
    journaltitle = {Enseign. Math. (2)},
    volume       = {58},
    number       = {1-2},
    pages        = {61--97},
    year         = {2012},
    doi          = {10.4171/LEM/58-1-3},
}

@book{hartshorne,
    title     = {Algebraic Geometry},
    author    = {Robin Hartshorne},
    year      = {1977},
    publisher = {Springer Science+Business Media, Inc.}}

\par\bigskip

\noindent\textsc{Faculty of Mathematics and Computer Science,
UniDistance Suisse, Brig,\\ Switzerland}

\noindent\textit{E-mail address:}
\href{mailto:alois.schaffler@unidistance.ch}{alois.schaffler@unidistance.ch}

\noindent\textsc{ORCID:}
\href{https://orcid.org/0009-0009-6488-9105}
{0009-0009-6488-9105}
\end{document}